\documentclass[11pt,a4paper]{article}
\usepackage{amsmath,amssymb,amsthm}
\usepackage{graphicx}
\usepackage{booktabs}
\usepackage{geometry}
\usepackage[hidelinks,bookmarks=true,bookmarksnumbered=true,unicode=true]{hyperref}

\theoremstyle{plain}
\newtheorem{theorem}{Theorem}
\newtheorem{lemma}[theorem]{Lemma}

\theoremstyle{definition}
\newtheorem{remark}{Remark}

\title{Explicit Robin Green's Functions for the Laplace Equation on Annuli and Spherical Shells}

\author{Ming Yang\footnote{Ming Yang (Corresponding author) School of Mathematics, Southeast University, Nanjing, 210096, P.R.China, email: \texttt{yangming@seu.edu.cn}}\quad\  and\quad Wangzixuan Cao\footnote{Wangzixuan Cao (Contributed to limit analysis and numerical validation) Department of Mathematics,\\
King's College London, Strand, London WC2R 2LS, UK, email: \texttt{caocalvin6@gmail.com}}}
\date{}

\begin{document}

\maketitle

\begin{abstract}
We derive explicit series representations of the Robin Green's functions for the Laplace equation on annuli and spherical shells, allowing independent positive impedances on the inner and outer boundaries. The Green's function is decomposed into the free-space fundamental solution and a harmonic correction expanded in Fourier or spherical-harmonic modes. All modal coefficients are obtained in closed algebraic form, and the series, together with their radial derivatives, converge uniformly up to the boundary. We also determine the complete collection of Dirichlet and Neumann limits, including the mixed Dirichlet--Neumann problems. Taken together, these results provide a unified explicit construction of Green's functions for all nine Dirichlet/Robin/Neumann boundary-condition combinations on the two boundary components, with the two-parameter Robin--Robin kernel as the master formula. A single Neumann boundary condition remains nondegenerate and yields two structurally different mixed kernels. The pure Neumann combination is the only degenerate one: after subtraction of a single explicit divergent constant it yields a path-dependent family of constant-flux kernels. The symmetric path gives the uniform-flux kernel in both dimensions. Numerical tests against directly evaluated boundary data confirm the formulas and their geometric convergence.
\end{abstract}



\section{Introduction}\label{sec:intro}

In this paper, we consider the Green's function for the Laplace equation with Robin boundary conditions, defined by
\begin{equation}\label{eq:robin-problem}
\begin{cases}
\Delta G(x,x_0) = -\delta(x-x_0), & x\in\Omega,\quad x_0\in\Omega,\\[4pt]
\displaystyle\frac{\partial G}{\partial n} + \alpha G = 0, & x\in\partial\Omega,
\end{cases}
\end{equation}
where $\Omega$ is an annular or spherical shell domain, $\delta(\cdot)$ is the Dirac delta function, $x_0$ is the fixed source point, $n$ is the unit outer normal vector of the boundary $\partial\Omega$, and $\alpha>0$ is the impedance parameter, which may take different values $\alpha_1$ and $\alpha_2$ on the two boundary components, as specified in \eqref{eq:annulus-problem} and \eqref{eq:shell-problem}.\smallskip

The Green's function plays a fundamental role in potential theory, heat conduction, and acoustic and electromagnetic scattering~\cite{CourantHilbert,Duffy}. The Robin problem on general domains has been studied extensively by Daners~\cite{Daners}, and Green's functions for elliptic and parabolic systems with Robin-type boundary conditions by Choi and Kim~\cite{ChoiKim}. On simply connected domains, explicit formulas are known for the Robin problem on disks and balls~\cite{Sadybekov,Karachik}, the ball case in all dimensions having a unified elementary treatment~\cite{YangBall}. Using complex-analytic reflection and Poisson-type integral representations, Begehr and Vaitekhovich constructed harmonic Robin functions for the unit disk, other plane domains, and the circular ring~\cite{BegehrVaitekhovich2010,BegehrVaitekhovich2013}; these constructions, however, require the \emph{same} impedance on both boundary components---the mixed case of different impedances was explicitly left open there~\cite{BegehrVaitekhovich2010}---and they are intrinsically two-dimensional and do not extend to three-dimensional shells; see also~\cite{BegehrBurgumbayevaShupeyeva}, where the solvability of the Robin problem for the Poisson equation is analyzed on admissible plane domains.\smallskip

For multiply connected domains, additional representation choices arise. Crowdy and Marshall~\cite{CrowdyMarshall} constructed Green's functions using the Schottky--Klein prime function, a transcendental function associated with the conformal structure of the domain, in infinite-product form that generally requires numerical evaluation; the closed algebraic modal coefficients obtained below provide a complementary, fully explicit alternative in this radially symmetric setting. For Helmholtz spectral problems on annuli and spherical shells, eigenvalue conditions involve roots of Bessel-function combinations, and fixed-wavenumber Green's functions involve Bessel or Hankel functions~\cite{CourantHilbert}; in the Laplace case treated here, no spectral root-finding is required. Under Dirichlet conditions, Grossi and Vujadinovi\'{c}~\cite{Grossi2016} obtained explicit Green's functions on higher-dimensional annuli using Gegenbauer polynomials and zonal harmonics, and Martinek and Thielman~\cite{Martinek} treated the Dirichlet problem for the reduced wave equation on a spherical annulus; more recently, Rago~\cite{Rago2025} gave an elegant explicit formula for the uniform-flux Neumann Green function on spherical shells in dimensions $N\ge3$. The Robin functions of Duren and Schiffer~\cite{Duren1991} belong to conformal geometry and potential theory---a notion distinct from the PDE Green's function considered here---and the harmonic Robin function of Begehr~\cite{Begehr2026} for doubly connected ring domains is an interpolation between the associated Green and Neumann functions, designed for integral representations of Robin-type problems rather than for the boundary-value problem~\eqref{eq:robin-problem} with two independently prescribed constant impedances. Read against the $3\times3$ grid of Dirichlet/Robin/Neumann conditions on the two boundary components (Table~\ref{tab:nine}), each of these constructions covers one or a few of the nine cells: \cite{BegehrVaitekhovich2010,BegehrVaitekhovich2013} give the equal-impedance Robin cell in two dimensions; \cite{CrowdyMarshall,Grossi2016} give the Dirichlet cell DD, in two and in higher dimensions respectively, with the Helmholtz analogue due to \cite{Martinek}; \cite{Rago2025} gives the pure Neumann cell NN on spherical shells in dimensions $N\ge3$, in the uniform-flux gauge and up to an additive constant; and \cite{Sadybekov,Karachik,YangBall} give the corresponding simply connected Robin kernels on the disk and the ball. The mixed cells DR, RD, DN, ND, RN, and NR, together with the two-parameter RR combination with independent impedances, are obtained here as limits of a single family; we are not aware of a previous construction covering all nine cells of Table~\ref{tab:nine} within one algebraic framework.\smallskip

Here we give a self-contained construction based on decomposing the Green's function into the free-space fundamental solution and a harmonic correction. Expanding the correction in the natural angular eigenbasis and matching the two Robin conditions term by term yields all modal coefficients in closed algebraic form through a nonsingular $2\times2$ system in every mode; Lemmas~\ref{lem:conv-2d} and~\ref{lem:conv-3d} establish uniform convergence of the correction and its radial derivative up to the boundary. The explicit two-parameter formulas make the full limiting structure transparent and yield all nine boundary-condition combinations of Table~\ref{tab:nine}, with the Robin--Robin kernel of Theorems~\ref{thm:annulus} and~\ref{thm:shell} as the master formula: the single Dirichlet and Neumann limits, the mixed Dirichlet--Neumann combinations, and the joint Dirichlet limit are nondegenerate, while the pure Neumann limit requires only the subtraction of one explicit divergent constant and produces a path-dependent family of constant-flux kernels---the symmetric path gives uniform flux in both dimensions and recovers the uniform-flux shell kernel of Rago~\cite{Rago2025}. It is therefore more accurate to speak of nine boundary-condition combinations than of nine individual Green's functions. The corresponding Helmholtz kernels are treated in the companion work~\cite{YangHelmholtz}; the present derivation is independent of Bessel-function quotients and addresses zero-mode degeneracies that have no fixed-wavenumber counterpart. \smallskip

The rest of the paper is organized as follows. Section~\ref{sec:2d} treats the two-dimensional annular domain, Section~\ref{sec:3d} the three-dimensional spherical shell, Section~\ref{sec:limits} examines the Dirichlet and Neumann limiting cases, Section~\ref{sec:numerical} presents numerical verification, and Section~\ref{sec:conclusion} concludes with a discussion of applications and extensions.

\section{Two-Dimensional Annular Domain}\label{sec:2d}

Let $\Omega=\{x\in\mathbb{R}^2\mid R_1<|x|<R_2\}$ be an annular domain. We consider the Robin Green's function for the Laplace equation on $\Omega$:
\begin{equation}\label{eq:annulus-problem}
\begin{cases}
\Delta G(x,x_0) = -\delta(x-x_0), & R_1<|x|<R_2,\quad R_1<|x_0|<R_2,\\[4pt]
\partial_n G(x,x_0) + \alpha_1 G(x,x_0) = 0, & |x|=R_1,\\[4pt]
\partial_n G(x,x_0) + \alpha_2 G(x,x_0) = 0, & |x|=R_2,
\end{cases}
\end{equation}
where the impedance parameters satisfy $\alpha_1>0$ and $\alpha_2>0$. We decompose the Green's function as
\begin{equation}\label{eq:decompose-2d}
G(x,x_0) = \phi_2(x-x_0) + v(x),
\end{equation}
where the free-space fundamental solution in two dimensions is
\begin{equation}\label{eq:phi2}
\phi_2(x-x_0) = -\frac{1}{2\pi}\ln|x-x_0|,
\end{equation}
which satisfies $\Delta\phi_2(x-x_0) = -\delta(x-x_0)$ for $x\in\mathbb{R}^2$. The auxiliary function $v(x)$ is harmonic in $\Omega$ and satisfies the Robin boundary conditions
\begin{equation}\label{eq:v-bcs-2d}
\begin{cases}
\mathcal{B}_1 v(x) = (-\partial_r + \alpha_1)v(x) = -\mathcal{B}_1\phi_2(x-x_0), & |x|=R_1,\\[4pt]
\mathcal{B}_2 v(x) = (\partial_r + \alpha_2)v(x) = -\mathcal{B}_2\phi_2(x-x_0), & |x|=R_2.
\end{cases}
\end{equation}

We introduce polar coordinates $x=(r,\theta)$ and $x_0=(r_0,\theta_0)$. Without loss of generality, we set $\theta_0=0$. Expanding $\phi_2(x-x_0)$ into a Fourier series in $\theta$, we obtain
\begin{equation}\label{eq:phi2-series}
\phi_2(x-x_0) = \begin{cases}
\displaystyle -\frac{1}{2\pi}\ln r_0 + \frac{1}{2\pi}\sum_{n=1}^{\infty}\frac{r^n}{n r_0^n}\cos n\theta, & r<r_0,\\[8pt]
\displaystyle -\frac{1}{2\pi}\ln r + \frac{1}{2\pi}\sum_{n=1}^{\infty}\frac{r_0^n}{n r^n}\cos n\theta, & r>r_0.
\end{cases}
\end{equation}
It follows that the boundary data are
\begin{equation}\label{eq:g1-g2}
\begin{aligned}
g_1(\theta) &= -\mathcal{B}_1\phi_2(x-x_0) = \frac{1}{2\pi}\ln r_0\,\mathcal{B}_1[1] - \frac{1}{2\pi}\sum_{n=1}^{\infty}\frac{\mathcal{B}_1[r^n]}{n r_0^n}\cos n\theta,\\
g_2(\theta) &= -\mathcal{B}_2\phi_2(x-x_0) = \frac{1}{2\pi}\mathcal{B}_2[\ln r] - \frac{1}{2\pi}\sum_{n=1}^{\infty}\frac{r_0^n}{n}\mathcal{B}_2[r^{-n}]\cos n\theta.
\end{aligned}
\end{equation}

On the other hand, since $v$ is harmonic, separation of variables yields the general form
\begin{equation}\label{eq:v-general-2d}
v(r,\theta) = A_0 + B_0\ln r + \sum_{n=1}^{\infty}(A_n r^n + B_n r^{-n})\cos n\theta.
\end{equation}
Substituting into the boundary operators, we have
\begin{equation}\label{eq:v-bcs-expanded}
\begin{aligned}
g_1(\theta) &= \mathcal{B}_1[1]A_0 + \mathcal{B}_1[\ln r]B_0 + \sum_{n=1}^{\infty}\bigl(A_n\mathcal{B}_1[r^n] + B_n\mathcal{B}_1[r^{-n}]\bigr)\cos n\theta,\\
g_2(\theta) &= \mathcal{B}_2[1]A_0 + \mathcal{B}_2[\ln r]B_0 + \sum_{n=1}^{\infty}\bigl(A_n\mathcal{B}_2[r^n] + B_n\mathcal{B}_2[r^{-n}]\bigr)\cos n\theta.
\end{aligned}
\end{equation}
Direct computation gives
\begin{equation}\label{eq:B-values}
\begin{aligned}
\mathcal{B}_1[1] &= \alpha_1, & \mathcal{B}_2[1] &= \alpha_2,\\
\mathcal{B}_1[\ln r] &= \alpha_1\ln R_1 - \frac{1}{R_1}, & \mathcal{B}_2[\ln r] &= \alpha_2\ln R_2 + \frac{1}{R_2},\\
\mathcal{B}_1[r^n] &= R_1^n\Bigl(\alpha_1 - \frac{n}{R_1}\Bigr), & \mathcal{B}_2[r^n] &= R_2^n\Bigl(\alpha_2 + \frac{n}{R_2}\Bigr),\\
\mathcal{B}_1[r^{-n}] &= R_1^{-n}\Bigl(\alpha_1 + \frac{n}{R_1}\Bigr), & \mathcal{B}_2[r^{-n}] &= R_2^{-n}\Bigl(\alpha_2 - \frac{n}{R_2}\Bigr).
\end{aligned}
\end{equation}

For $n=0$, we obtain the system
\begin{equation}\label{eq:n0-system}
\begin{cases}
\mathcal{B}_1[1]A_0 + \mathcal{B}_1[\ln r]B_0 = \dfrac{1}{2\pi}\ln r_0\,\mathcal{B}_1[1],\\[8pt]
\mathcal{B}_2[1]A_0 + \mathcal{B}_2[\ln r]B_0 = \dfrac{1}{2\pi}\mathcal{B}_2[\ln r].
\end{cases}
\end{equation}
Solving for $A_0$ and $B_0$ yields
\begin{equation}\label{eq:A0-B0}
A_0 = \frac{\mathcal{B}_2[\ln r]}{2\pi\Delta_0}\bigl(\ln r_0\,\mathcal{B}_1[1] - \mathcal{B}_1[\ln r]\bigr), \quad
B_0 = \frac{\mathcal{B}_1[1]}{2\pi\Delta_0}\bigl(\mathcal{B}_2[\ln r] - \ln r_0\,\mathcal{B}_2[1]\bigr),
\end{equation}
where
\begin{equation}\label{eq:Delta0}
\Delta_0 = \mathcal{B}_1[1]\mathcal{B}_2[\ln r] - \mathcal{B}_2[1]\mathcal{B}_1[\ln r] > 0.
\end{equation}

For $n\geq 1$, we obtain
\begin{equation}\label{eq:nn-system}
\begin{cases}
\mathcal{B}_1[r^n]A_n + \mathcal{B}_1[r^{-n}]B_n = -\dfrac{\mathcal{B}_1[r^n]}{2\pi n r_0^n},\\[8pt]
\mathcal{B}_2[r^n]A_n + \mathcal{B}_2[r^{-n}]B_n = -\dfrac{r_0^n}{2\pi n}\mathcal{B}_2[r^{-n}].
\end{cases}
\end{equation}
Solving for $A_n$ and $B_n$ yields
\begin{equation}\label{eq:An-Bn}
\begin{aligned}
A_n &= \frac{\mathcal{B}_2[r^{-n}]}{2\pi n\Delta_n}\bigl(r_0^n\mathcal{B}_1[r^{-n}] - r_0^{-n}\mathcal{B}_1[r^n]\bigr),\\
B_n &= \frac{\mathcal{B}_1[r^n]}{2\pi n\Delta_n}\bigl(r_0^{-n}\mathcal{B}_2[r^n] - r_0^n\mathcal{B}_2[r^{-n}]\bigr),
\end{aligned}
\end{equation}
where
\begin{equation}\label{eq:Deltan}
\Delta_n = \mathcal{B}_1[r^n]\mathcal{B}_2[r^{-n}] - \mathcal{B}_2[r^n]\mathcal{B}_1[r^{-n}] < 0.
\end{equation}

Finally, restoring the general angle $\theta-\theta_0$, we obtain the following theorem.\smallskip

\begin{theorem}\label{thm:annulus}
The Robin Green's function on the annulus is given by
\begin{equation}\label{eq:G-annulus}
G(x,x_0) = -\frac{1}{2\pi}\ln|x-x_0| + A_0 + B_0\ln r + \sum_{n=1}^{\infty}(A_n r^n + B_n r^{-n})\cos n(\theta-\theta_0),
\end{equation}
where $A_0, B_0, A_n, B_n$ and $\Delta_0, \Delta_n$ are defined by \eqref{eq:A0-B0}--\eqref{eq:Deltan}.
\end{theorem}\smallskip

\begin{proof}
The first term of \eqref{eq:G-annulus} is the free-space fundamental solution and carries the singularity at $x_0$. The remaining terms constitute the auxiliary function $v$ from \eqref{eq:v-general-2d} with coefficients determined by \eqref{eq:A0-B0}--\eqref{eq:Deltan}; it is harmonic in $\Omega$ and satisfies the Robin boundary conditions \eqref{eq:v-bcs-2d} by construction. Since $\Delta_0>0$ and $\Delta_n<0$, the $2\times2$ systems are uniquely solvable for all positive impedance parameters. The Fourier coefficients of the real-analytic boundary data \eqref{eq:g1-g2} decay geometrically, hence so do $A_n$ and $B_n$; therefore the series converges absolutely and uniformly on compact subsets of the annulus, and $v$ is real-analytic. Finally, symmetry in $x$ and $x_0$ follows from uniqueness and Green's second identity for the self-adjoint Robin problem.
\end{proof}

\begin{lemma}[Convergence up to the boundary]\label{lem:conv-2d}
Let $R_1<|x_0|<R_2$ and set
\begin{equation}\label{eq:q-2d}
q=\max\Bigl\{\frac{R_1}{r_0},\,\frac{r_0}{R_2}\Bigr\}<1.
\end{equation}
Then there exists a constant $C>0$ independent of $n$ such that
\begin{equation}\label{eq:decay-2d}
|A_n|\le C\,n^{-1}\Bigl(\frac{r_0}{R_2^{2}}\Bigr)^{\!n},\qquad
|B_n|\le C\,n^{-1}\Bigl(\frac{R_1^{2}}{r_0}\Bigr)^{\!n},\qquad n\ge 1,
\end{equation}
and $|A_0|+|B_0|\le C(1+|\ln r_0|)$. Consequently the series in \eqref{eq:v-general-2d} converges absolutely and uniformly on the closed annulus $\overline{\Omega}$, and may be differentiated term by term. In particular, $v$ is real-analytic in $\Omega$, continuous on $\overline{\Omega}$, and the Robin boundary conditions \eqref{eq:v-bcs-2d} hold in the classical sense on both boundary circles.
\end{lemma}

\begin{proof}
The boundary data \eqref{eq:g1-g2} are real-analytic on each boundary circle, and their Fourier coefficients are explicitly
\[
\frac{|\mathcal{B}_1[r^n]|}{2\pi n r_0^n}\le C\Bigl(\frac{R_1}{r_0}\Bigr)^{\!n},
\qquad
\frac{r_0^n|\mathcal{B}_2[r^{-n}]|}{2\pi n}\le C\Bigl(\frac{r_0}{R_2}\Bigr)^{\!n},
\]
since $\mathcal{B}_1[r^n]=R_1^n(\alpha_1-n/R_1)$ and $\mathcal{B}_2[r^{-n}]=R_2^{-n}(\alpha_2-n/R_2)$. Moreover, a direct computation from \eqref{eq:Deltan} shows that for all sufficiently large $n$,
\[
|\Delta_n|\ \ge\ c\,n^{2}\Bigl(\frac{R_2}{R_1}\Bigr)^{\!n},
\]
because the dominant term in \eqref{eq:Deltan} is $-\mathcal{B}_2[r^n]\mathcal{B}_1[r^{-n}]=-(R_2/R_1)^n(\alpha_2+n/R_2)(\alpha_1+n/R_1)$, which is consistent with $\Delta_n<0$. Substituting these bounds into \eqref{eq:An-Bn} gives
\[
|A_n|\le C\,n^{-1}\Bigl(\frac{r_0}{R_2^{2}}\Bigr)^{\!n}
\quad\text{and}\quad
|B_n|\le C\,n^{-1}\Bigl(\frac{R_1^{2}}{r_0}\Bigr)^{\!n},
\]
which is \eqref{eq:decay-2d}; the estimate for $A_0,B_0$ follows from \eqref{eq:A0-B0} and $\Delta_0>0$. Note that $rr_0/R_2^2\le r_0/R_2\le q$ for $r\le R_2$ and $R_1^2/(r_0r)\le R_1/r_0\le q$ for $r\ge R_1$, so the general term of \eqref{eq:v-general-2d} is bounded by $Cn^{-1}q^{n}$; applying $\partial_r$ or $\partial_r+\alpha$ to it only contributes a factor of order $n$ (with $r\in[R_1,R_2]$ bounded away from $0$ and $\infty$). Since $\sum_{n\ge1}q^n<\infty$, the series in \eqref{eq:v-general-2d} and its first radial derivatives converge absolutely and uniformly on $\overline{\Omega}$. Term-by-term application of $\mathcal{B}_1,\mathcal{B}_2$ is therefore legitimate, and the boundary conditions \eqref{eq:v-bcs-2d} follow from the construction of the coefficients.
\end{proof}

\begin{remark}
The strict inequality $R_1<|x_0|<R_2$ is essential in Lemma~\ref{lem:conv-2d}: if the source point approaches a boundary component, then $q\to1$ in \eqref{eq:q-2d} and the geometric convergence degenerates. This is the precise sense in which the point source must be kept away from the boundary.
\end{remark}

\begin{remark}
The sign properties $\Delta_0>0$ and $\Delta_n<0$ ensure that the system is well-posed for all positive impedance parameters. In the limit $\alpha_1,\alpha_2\to\infty$, the Robin condition reduces to Dirichlet, and our formulas recover the classical Dirichlet Green's function for the annulus.
\end{remark}

\section{Three-Dimensional Spherical Shell Domain}\label{sec:3d}

Let $\Omega=\{x\in\mathbb{R}^3\mid R_1<|x|<R_2\}$ be a spherical shell domain. We consider the Robin Green's function for the Laplace equation on $\Omega$:
\begin{equation}\label{eq:shell-problem}
\begin{cases}
\Delta G(x,x_0) = -\delta(x-x_0), & R_1<|x|<R_2,\quad R_1<|x_0|<R_2,\\[4pt]
\partial_n G(x,x_0) + \alpha_1 G(x,x_0) = 0, & |x|=R_1,\\[4pt]
\partial_n G(x,x_0) + \alpha_2 G(x,x_0) = 0, & |x|=R_2,
\end{cases}
\end{equation}
where $\alpha_1>0$ and $\alpha_2>0$. We decompose the Green's function as
\begin{equation}\label{eq:decompose-3d}
G(x,x_0) = \phi_3(x-x_0) + v(x),
\end{equation}
where the free-space fundamental solution in three dimensions is
\begin{equation}\label{eq:phi3}
\phi_3(x-x_0) = \frac{1}{4\pi|x-x_0|},
\end{equation}
which satisfies $\Delta\phi_3(x-x_0) = -\delta(x-x_0)$ for $x\in\mathbb{R}^3$. The auxiliary function $v(x)$ satisfies
\begin{equation}\label{eq:v-bcs-3d}
\begin{cases}
\mathcal{B}_1 v(x) = (-\partial_r + \alpha_1)v(x) = -\mathcal{B}_1\phi_3(x-x_0), & |x|=R_1,\\[4pt]
\mathcal{B}_2 v(x) = (\partial_r + \alpha_2)v(x) = -\mathcal{B}_2\phi_3(x-x_0), & |x|=R_2.
\end{cases}
\end{equation}

We use spherical coordinates $x=(r,\theta,\varphi)$ and $x_0=(r_0,\theta_0,\varphi_0)$. Expanding $\phi_3(x-x_0)$ into a spherical harmonic series, we obtain
\begin{equation}\label{eq:phi3-series}
\phi_3(x-x_0) = \begin{cases}
\displaystyle\sum_{n=0}^{\infty}\sum_{m=-n}^{n}\frac{1}{2n+1}\frac{r^n}{r_0^{n+1}}Y_{nm}(\theta,\varphi)\overline{Y_{nm}}(\theta_0,\varphi_0), & r<r_0,\\[8pt]
\displaystyle\sum_{n=0}^{\infty}\sum_{m=-n}^{n}\frac{1}{2n+1}\frac{r_0^n}{r^{n+1}}Y_{nm}(\theta,\varphi)\overline{Y_{nm}}(\theta_0,\varphi_0), & r>r_0.
\end{cases}
\end{equation}
Throughout, $Y_{nm}$ denote the standard complex orthonormal spherical harmonics, and the overline denotes complex conjugation, so that $\overline{Y_{nm}}(\theta_0,\varphi_0)$ is the complex conjugate of the spherical harmonic evaluated at the source direction. Equivalently, one may use real orthonormal (tesseral) spherical harmonics, in which case the conjugation is simply omitted and all formulas below remain valid verbatim.

It follows that the boundary data are
\begin{equation}\label{eq:g1-g2-3d}
\begin{aligned}
g_1(\theta,\varphi) &= -\sum_{n=0}^{\infty}\sum_{m=-n}^{n}\frac{1}{2n+1}\frac{\mathcal{B}_1[r^n]}{r_0^{n+1}}Y_{nm}(\theta,\varphi)\overline{Y_{nm}}(\theta_0,\varphi_0),\\
g_2(\theta,\varphi) &= -\sum_{n=0}^{\infty}\sum_{m=-n}^{n}\frac{1}{2n+1}r_0^n\mathcal{B}_2[r^{-n-1}]Y_{nm}(\theta,\varphi)\overline{Y_{nm}}(\theta_0,\varphi_0).
\end{aligned}
\end{equation}

On the other hand, since $v$ is harmonic, separation of variables yields the general form
\begin{equation}\label{eq:v-general-3d}
v(r,\theta,\varphi) = \sum_{n=0}^{\infty}\sum_{m=-n}^{n}\bigl(A_n r^n + B_n r^{-n-1}\bigr)Y_{nm}(\theta,\varphi)\overline{Y_{nm}}(\theta_0,\varphi_0).
\end{equation}
Substituting into the boundary operators, we have
\begin{equation}\label{eq:v-bcs-expanded-3d}
\begin{aligned}
g_1(\theta,\varphi) &= \sum_{n=0}^{\infty}\sum_{m=-n}^{n}\bigl(A_n\mathcal{B}_1[r^n] + B_n\mathcal{B}_1[r^{-n-1}]\bigr)Y_{nm}(\theta,\varphi)\overline{Y_{nm}}(\theta_0,\varphi_0),\\
g_2(\theta,\varphi) &= \sum_{n=0}^{\infty}\sum_{m=-n}^{n}\bigl(A_n\mathcal{B}_2[r^n] + B_n\mathcal{B}_2[r^{-n-1}]\bigr)Y_{nm}(\theta,\varphi)\overline{Y_{nm}}(\theta_0,\varphi_0).
\end{aligned}
\end{equation}
Direct computation gives
\begin{equation}\label{eq:B-values-3d}
\begin{aligned}
\mathcal{B}_1[r^n] &= R_1^n\Bigl(\alpha_1 - \frac{n}{R_1}\Bigr), & \mathcal{B}_2[r^n] &= R_2^n\Bigl(\alpha_2 + \frac{n}{R_2}\Bigr),\\
\mathcal{B}_1[r^{-n-1}] &= \frac{1}{R_1^{n+1}}\Bigl(\alpha_1 + \frac{n+1}{R_1}\Bigr), & \mathcal{B}_2[r^{-n-1}] &= \frac{1}{R_2^{n+1}}\Bigl(\alpha_2 - \frac{n+1}{R_2}\Bigr).
\end{aligned}
\end{equation}

For $n\geq 0$, we obtain the system
\begin{equation}\label{eq:nn-system-3d}
\begin{cases}
\mathcal{B}_1[r^n]A_n + \mathcal{B}_1[r^{-n-1}]B_n = -\dfrac{\mathcal{B}_1[r^n]}{(2n+1)r_0^{n+1}},\\[8pt]
\mathcal{B}_2[r^n]A_n + \mathcal{B}_2[r^{-n-1}]B_n = -\dfrac{r_0^n}{2n+1}\mathcal{B}_2[r^{-n-1}].
\end{cases}
\end{equation}
Solving for $A_n$ and $B_n$ yields
\begin{equation}\label{eq:An-Bn-3d}
\begin{aligned}
A_n &= \frac{\mathcal{B}_2[r^{-n-1}]}{(2n+1)\Delta_n}\bigl(r_0^n\mathcal{B}_1[r^{-n-1}] - r_0^{-n-1}\mathcal{B}_1[r^n]\bigr),\\
B_n &= \frac{\mathcal{B}_1[r^n]}{(2n+1)\Delta_n}\bigl(r_0^{-n-1}\mathcal{B}_2[r^n] - r_0^n\mathcal{B}_2[r^{-n-1}]\bigr),
\end{aligned}
\end{equation}
where
\begin{equation}\label{eq:Deltan-3d}
\Delta_n = \mathcal{B}_1[r^n]\mathcal{B}_2[r^{-n-1}] - \mathcal{B}_2[r^n]\mathcal{B}_1[r^{-n-1}] < 0.
\end{equation}

\begin{theorem}\label{thm:shell}
The Robin Green's function on the spherical shell is given by
\begin{equation}\label{eq:G-shell}
G(x,x_0) = \frac{1}{4\pi|x-x_0|} + \sum_{n=0}^{\infty}\sum_{m=-n}^{n}\bigl(A_n r^n + B_n r^{-n-1}\bigr)Y_{nm}(\theta,\varphi)\overline{Y_{nm}}(\theta_0,\varphi_0),
\end{equation}
where $A_n, B_n$ and $\Delta_n$ are defined by \eqref{eq:An-Bn-3d}--\eqref{eq:Deltan-3d}.
\end{theorem}

\begin{proof}
The first term of \eqref{eq:G-shell} is the free-space fundamental solution and carries the singularity at $x_0$. The double series is the auxiliary function $v$ from \eqref{eq:v-general-3d} with coefficients determined by \eqref{eq:An-Bn-3d}--\eqref{eq:Deltan-3d}; it is harmonic in $\Omega$ and satisfies the Robin boundary conditions \eqref{eq:v-bcs-3d} by construction. Since $\Delta_n<0$ for all $n\geq0$, the $2\times2$ systems are uniquely solvable for all positive impedance parameters. The spherical harmonic coefficients of the real-analytic boundary data \eqref{eq:g1-g2-3d} decay geometrically, hence so do $A_n$ and $B_n$; therefore the series converges absolutely and uniformly on compact subsets of the shell, and $v$ is real-analytic. Symmetry in $x$ and $x_0$ follows from uniqueness and Green's second identity for the self-adjoint Robin problem.
\end{proof}

\begin{lemma}[Convergence up to the boundary]\label{lem:conv-3d}
Let $R_1<|x_0|<R_2$ and let $q$ be as in \eqref{eq:q-2d}. Then there exists a constant $C>0$ independent of $n$ such that
\begin{equation}\label{eq:decay-3d}
|A_n|\le C\,n^{-1}R_2^{-1}\Bigl(\frac{r_0}{R_2^{2}}\Bigr)^{\!n},\qquad
|B_n|\le C\,n^{-1}R_1\,r_0^{-1}\Bigl(\frac{R_1^{2}}{r_0}\Bigr)^{\!n},\qquad n\ge 1,
\end{equation}
and $|A_0|+|B_0|\le C$, where $A_n,B_n$ are given by \eqref{eq:An-Bn-3d}. Consequently the double series in \eqref{eq:v-general-3d} converges absolutely and uniformly on the closed shell $\overline{\Omega}$, and may be differentiated term by term with respect to $r$. In particular, $v$ is real-analytic in $\Omega$, continuous on $\overline{\Omega}$, and the Robin boundary conditions \eqref{eq:v-bcs-3d} hold in the classical sense on both boundary spheres.
\end{lemma}

\begin{proof}
The modal boundary data contain the geometric factors $R_1^n r_0^{-n-1}$ on the inner sphere and $r_0^nR_2^{-n-1}$ on the outer sphere, apart from factors growing at most linearly in $n$. The same computation as in Lemma~\ref{lem:conv-2d}, now based on \eqref{eq:Deltan-3d} and \eqref{eq:An-Bn-3d}, gives $|\Delta_n|\ge c\,n^{2}(R_2/R_1)^{n}$ asymptotically and hence
\[
|A_n|\le C\,n^{-1}R_2^{-1}\Bigl(\frac{r_0}{R_2^{2}}\Bigr)^{\!n},
\qquad
|B_n|\le C\,n^{-1}R_1\,r_0^{-1}\Bigl(\frac{R_1^{2}}{r_0}\Bigr)^{\!n}
\]
for $n\ge1$; the case $n=0$ follows directly from \eqref{eq:An-Bn-3d}. Since $rr_0/R_2^2\le r_0/R_2\le q$ and $R_1^2/(r_0r)\le R_1/r_0\le q$ for $r\in[R_1,R_2]$, the general term of \eqref{eq:v-general-3d} is bounded by $Cn^{-1}q^{n}$ for $n\ge1$; the factor $2n+1$ coming from the addition theorem and the factor $n$ from radial differentiation are then both absorbed by the geometric decay, since $\sum_{n\ge0}(2n+1)q^{n}<\infty$ for $q<1$. Term-by-term application of $\mathcal{B}_1,\mathcal{B}_2$ is therefore legitimate, and the boundary conditions \eqref{eq:v-bcs-3d} follow from the construction of the coefficients. The constants are independent of the impedances: for $n\ge1$ this follows from the scaled modal systems of Section~\ref{sec:limits}, whose bounds are uniform on the whole compactified impedance square $[0,\infty]^2$; the zero mode is not uniform near $(0,0)$---its singular behavior is precisely the content of Theorem~\ref{thm:double-neu}. This uniformity is what legitimizes the termwise passages to the limit in Section~\ref{sec:limits}.
\end{proof}

\begin{remark}[Higher-dimensional shells]\label{rem:higher-d}
The construction extends verbatim to spherical shells in $\mathbb{R}^d$ for any $d\geq 4$. Indeed, with $\omega_d=2\pi^{d/2}/\Gamma(d/2)$ the area of the unit sphere, the fundamental solution $\phi_d(x)=((d-2)\omega_d)^{-1}|x|^{2-d}$ admits the expansion
\begin{equation}\label{eq:phid-series}
\phi_d(x-x_0)=\sum_{n=0}^{\infty}\frac{1}{2n+d-2}\,\frac{r_{<}^{\,n}}{r_{>}^{\,n+d-2}}\sum_{m=1}^{N(d,n)}Y_{nm}(\omega)\overline{Y_{nm}}(\omega_0),
\end{equation}
where $r_<=\min(r,r_0)$, $r_>=\max(r,r_0)$, and $Y_{nm}$ are the orthonormal hyperspherical harmonics on $\mathbb{S}^{d-1}$. The harmonic correction takes the form $\sum_{n,m}\bigl(A_n r^n+B_n r^{-(n+d-2)}\bigr)Y_{nm}(\omega)\overline{Y_{nm}}(\omega_0)$, and the modal coefficients are determined by a $2\times 2$ system identical in structure to \eqref{eq:nn-system-3d}, with $n+1$ replaced by $n+d-2$ and $2n+1$ replaced by $2n+d-2$. We have presented $d=3$ explicitly because it is the case of direct physical interest; no new idea is needed for $d\geq 4$.
\end{remark}

\begin{remark}
In the axisymmetric case where the source point lies on the $z$-axis ($\theta_0=0$), the addition formula for spherical harmonics reduces the double summation to a single summation over Legendre polynomials:
\begin{equation}\label{eq:addition}
\sum_{m=-n}^{n} Y_{nm}(\theta,\varphi)\overline{Y_{nm}}(0,0) = \frac{2n+1}{4\pi}P_n(\cos\theta),
\end{equation}
which significantly simplifies both the analytical expressions and numerical computations.
\end{remark}

\section{Limiting Cases: Dirichlet and Neumann}\label{sec:limits}

The Robin family contains the classical Dirichlet and Neumann boundary conditions as limiting regimes, and the explicit formulas of Theorems~\ref{thm:annulus} and~\ref{thm:shell} make this structure transparent. Throughout this section we write $G_\alpha$ for the Green's function with impedance pair $\alpha=(\alpha_1,\alpha_2)$, and we treat the annulus and the spherical shell simultaneously, indicating the dimension where necessary. Since each boundary component can independently carry a Dirichlet, Robin, or Neumann condition, there are nine boundary-condition combinations in total, and Table~\ref{tab:nine} records where each of them is obtained. The Robin--Robin combination (RR) is the master formula of Sections~\ref{sec:2d}--\ref{sec:3d}. Section~\ref{subsec:dir-lim} treats the Dirichlet limits $\alpha_i\to\infty$ (combinations RD, DR, and their joint limit DD), and Section~\ref{subsec:neu-lim} the single Neumann limits $\alpha_i\to0^{+}$ (combinations NR, RN); all six of these limits are nondegenerate, and the mixed combinations DN and ND follow by successive limits, again without regularization. Only the pure Neumann combination NN, treated in Section~\ref{subsec:double-neu}, is degenerate and requires the subtraction of an explicit constant. Note that Table~\ref{tab:nine} lists nine boundary-condition combinations rather than nine individual Green's functions: the NN entry comprises a one-parameter family of constant-flux kernels, still defined up to an additive constant, whose flux distribution between the two boundary components depends on the limiting impedance ratio.

\begin{table}[htbp]
\centering
\caption{The nine Dirichlet/Robin/Neumann boundary-condition combinations on the inner and outer boundary components, and where each kernel is obtained. RR is the master formula; every other entry is a limit of it, and only NN requires regularization.}
\label{tab:nine}\vspace{0.2cm}
\begin{tabular}{@{}llll@{}}
\toprule
\textbf{Inner $\backslash$ Outer}\  & \textbf{Dirichlet} & \textbf{Robin} & \textbf{Neumann} \\
\midrule
\textbf{Dirichlet} & DD: joint limit, \S\ref{subsec:dir-lim} & DR: $\alpha_1\to\infty$, \S\ref{subsec:dir-lim} & DN: successive limits, \S\ref{subsec:dir-lim} \\
\textbf{Robin} & RD: $\alpha_2\to\infty$, \S\ref{subsec:dir-lim} & RR: Theorems~\ref{thm:annulus}, \ref{thm:shell} & RN: $\alpha_2\to0^{+}$, \S\ref{subsec:neu-lim} \\
\textbf{Neumann} & ND: successive limits, \S\ref{subsec:dir-lim} & NR: $\alpha_1\to0^{+}$, \S\ref{subsec:neu-lim} & NN: regularized, \S\ref{subsec:double-neu} \\
\bottomrule
\end{tabular}
\end{table}

For the termwise limit passages below we need bounds that are \emph{uniform in the impedances}. For $n\ge1$, write $p=n+d-2$ and normalize the radial basis to $f_n(r)=(r/R_2)^n$ and $g_n(r)=(R_1/r)^p$, denoting the corresponding coefficients by $a_n=A_nR_2^n$ and $b_n=B_nR_1^{-p}$. Divide the first row of the modal system \eqref{eq:nn-system} (resp.\ \eqref{eq:nn-system-3d}) by $\alpha_1+p/R_1$ and the second row by $\alpha_2+n/R_2$. Both off-diagonal entries then equal $1$; the diagonal entries are bounded in absolute value by $(R_1/R_2)^n$ and $(p/n)(R_1/R_2)^p$, respectively, so the product of the diagonals is bounded by $(p/n)(R_1/R_2)^{n+p}\to0$ \emph{uniformly in} $(\alpha_1,\alpha_2)\in[0,\infty]^2$. Hence $|\Delta_n|\ge\tfrac12$ (say) for all sufficiently large $n$, with threshold independent of the impedances. The normalized right-hand sides are bounded by $Cq^n/n$, with $q$ from \eqref{eq:q-2d}; radial differentiation contributes at most a factor of order $n$, and in dimension three the angular sum is bounded by $(2n+1)/(4\pi)$ via Cauchy--Schwarz and the addition theorem. For the finitely many remaining modes the determinant stays nonzero on the compactified impedance square $[0,\infty]^2$: each row then represents a Robin ($\alpha_i\in(0,\infty)$), Neumann ($\alpha_i=0$), or Dirichlet ($\alpha_i=\infty$) condition, and the energy identity excludes a nonzero harmonic mode of degree $n\ge1$ with homogeneous data of any such type. It follows that the coefficients $A_n,B_n$ obey geometric bounds that are uniform on the whole of $[0,\infty]^2$, and these bounds justify the termwise passages to the limit for all positive modes; the zero mode is treated separately in Sections~\ref{subsec:neu-lim}--\ref{subsec:double-neu}.

\subsection{Dirichlet limits}\label{subsec:dir-lim}

\begin{theorem}[Dirichlet limits]\label{thm:dir-lim}
Fix $\alpha_2>0$. As $\alpha_1\to\infty$, $G_\alpha$ converges uniformly on compact subsets of $\overline{\Omega}\setminus\{x_0\}$ to the Green's function $G_{\mathrm{D}1}$ of the mixed problem
\[
G_{\mathrm{D}1}=0\ \ (|x|=R_1),\qquad \partial_n G_{\mathrm{D}1}+\alpha_2 G_{\mathrm{D}1}=0\ \ (|x|=R_2),
\]
whose harmonic correction is obtained from \eqref{eq:v-general-2d}--\eqref{eq:v-general-3d} with
\begin{equation}\label{eq:dir-coeff}
B_n=-R_1^{2n}\Bigl(A_n+\frac{1}{2\pi n r_0^{\,n}}\Bigr)\ \ (n\ge1,\ d=2),\qquad B_n=-R_1^{2n+1}\Bigl(A_n+\frac{1}{(2n+1)r_0^{\,n+1}}\Bigr)\ \ (n\ge0,\ d=3),
\end{equation}
and $(A_n)$ determined by the remaining Robin row; the additive terms record the Dirichlet boundary data $-\phi_d$ of the correction. The same statement holds with $1\leftrightarrow2$. In particular, the joint limit $(\alpha_1,\alpha_2)\to(\infty,\infty)$ recovers the classical Dirichlet Green's function of the annulus (resp.\ spherical shell). Successive limits $(\alpha_1,\alpha_2)\to(\infty,0)$ and $(\alpha_1,\alpha_2)\to(0,\infty)$ yield the mixed Dirichlet--Neumann and Neumann--Dirichlet kernels, respectively, without regularization.
\end{theorem}

\begin{proof}
Divide the first row of the modal system \eqref{eq:nn-system} (resp.\ \eqref{eq:nn-system-3d}) by $\alpha_1$ and pass to the limit. Since $\mathcal{B}_1[r^n]/\alpha_1\to R_1^{n}$ and $\mathcal{B}_1[r^{-n}]/\alpha_1\to R_1^{-n}$ in dimension two (and similarly with $R_1^{-n-1}$ in dimension three), the limiting system is exactly the modal system of the mixed Dirichlet--Robin problem; its determinant is nonzero for every $n$ (in dimension two it equals $\Delta_n$ with $\alpha_1$ replaced by a Dirichlet row, which is still negative). Explicitly, the limiting first row reads $A_nR_1^{n}+B_nR_1^{-n}=-R_1^{n}/(2\pi n r_0^{\,n})$ in dimension two and $A_nR_1^{n}+B_nR_1^{-n-1}=-R_1^{n}/((2n+1)r_0^{\,n+1})$ in dimension three, which gives \eqref{eq:dir-coeff}. The coefficient ratios in \eqref{eq:An-Bn} (resp.\ \eqref{eq:An-Bn-3d}) remain bounded as $\alpha_1\to\infty$---indeed the factors $\alpha_1$ cancel between numerator and determinant---and the scaled-system bounds of Section~\ref{sec:limits} hold uniformly for $\alpha_1\in[1,\infty]$, so the Weierstrass $M$-test justifies termwise passage to the limit. For the zero mode in dimension two, dividing the first row of \eqref{eq:n0-system} by $\alpha_1$ yields $A_0+B_0\ln R_1=\frac{1}{2\pi}\ln r_0$, which is precisely the constant Fourier mode of $-\phi_2$ on $|x|=R_1$; the remaining row determines $B_0$ from the outer Robin condition. The joint Dirichlet limit is handled identically with both rows divided by the corresponding $\alpha_i$; the mixed Dirichlet--Neumann limits follow by subsequently applying the nondegenerate single-Neumann passage.
\end{proof}

\subsection{Single Neumann limits}\label{subsec:neu-lim}

\begin{theorem}[Single Neumann limits]\label{thm:neu-lim}
Let one impedance tend to zero while the other stays positive. Because the inner and outer normals are opposite, the two cases give \emph{different} limiting kernels.

(i) (Inner Neumann) Fix $\alpha_2>0$ and let $\alpha_1\to0^{+}$. Then
\[
\Delta_0\ \longrightarrow\ \frac{\alpha_2}{R_1}>0\quad(d=2),\qquad
\Delta_0\ \longrightarrow\ -\frac{\alpha_2}{R_1^{2}}<0\quad(d=3),
\]
and $G_\alpha$ converges uniformly on compact subsets of $\overline{\Omega}\setminus\{x_0\}$ to the Green's function of the mixed problem
\[
\partial_n G=0\ \ (|x|=R_1),\qquad \partial_n G+\alpha_2 G=0\ \ (|x|=R_2),
\]
whose zero mode is
\[
A_0=\frac{1}{2\pi}\Bigl(\ln R_2+\frac{1}{\alpha_2 R_2}\Bigr),\qquad B_0=0\qquad(d=2),
\]
\[
A_0=\frac{1}{\alpha_2 R_2^{2}}-\frac{1}{R_2},\qquad B_0=0\qquad(d=3),
\]
and whose coefficients of order $n\ge1$ are obtained by evaluating \eqref{eq:An-Bn} (resp.\ \eqref{eq:An-Bn-3d}) at $\alpha_1=0$.

(ii) (Outer Neumann) Fix $\alpha_1>0$ and let $\alpha_2\to0^{+}$. Then
\[
\Delta_0\ \longrightarrow\ \frac{\alpha_1}{R_2}>0\quad(d=2),\qquad
\Delta_0\ \longrightarrow\ -\frac{\alpha_1}{R_2^{2}}<0\quad(d=3),
\]
and $G_\alpha$ converges uniformly on compact subsets of $\overline{\Omega}\setminus\{x_0\}$ to the Green's function of the mixed problem
\[
\partial_n G+\alpha_1 G=0\ \ (|x|=R_1),\qquad \partial_n G=0\ \ (|x|=R_2),
\]
whose zero mode is
\[
A_0=\frac{1}{2\pi}\Bigl(\ln\frac{r_0}{R_1}+\frac{1}{\alpha_1 R_1}\Bigr),\qquad B_0=\frac{1}{2\pi}\qquad(d=2),
\]
\[
A_0=\frac{1}{R_1}-\frac{1}{r_0}+\frac{1}{\alpha_1 R_1^{2}},\qquad B_0=-1\qquad(d=3),
\]
and whose coefficients of order $n\ge1$ are obtained by evaluating \eqref{eq:An-Bn} (resp.\ \eqref{eq:An-Bn-3d}) at $\alpha_2=0$.

In particular, the formulas of Theorems~\ref{thm:annulus} and~\ref{thm:shell} extend continuously to $(\alpha_1,0)$ and $(0,\alpha_2)$: no regularization is needed in either single Neumann limit.
\end{theorem}

\begin{proof}
The determinant $\Delta_0$ expands as
\[
\Delta_0=\alpha_1\alpha_2\ln\frac{R_2}{R_1}+\frac{\alpha_1}{R_2}+\frac{\alpha_2}{R_1}\quad(d=2),
\]
\[
\Delta_0=\frac{\alpha_1}{R_2}\Bigl(\alpha_2-\frac1{R_2}\Bigr)-\frac{\alpha_2}{R_1}\Bigl(\alpha_1+\frac1{R_1}\Bigr)
=-\frac{\alpha_1}{R_2^{2}}-\frac{\alpha_2}{R_1^{2}}+O(\alpha_1\alpha_2)\quad(d=3),
\]
which gives the stated limiting values in both cases. At $\alpha_1=0$ one has $\mathcal{B}_1[1]=0$, $\mathcal{B}_1[\ln r]=-1/R_1$, $\mathcal{B}_1[r^n]=-nR_1^{n-1}$, $\mathcal{B}_1[r^{-n}]=nR_1^{-n-1}$ in dimension two and $\mathcal{B}_1[r^{-1}]=R_1^{-2}$ in dimension three; at $\alpha_2=0$ one has $\mathcal{B}_2[1]=0$, $\mathcal{B}_2[\ln r]=1/R_2$, $\mathcal{B}_2[r^n]=nR_2^{n-1}$, $\mathcal{B}_2[r^{-n}]=-nR_2^{-n-1}$ and $\mathcal{B}_2[r^{-1}]=-R_2^{-2}$. Substituting these values into \eqref{eq:A0-B0} and \eqref{eq:An-Bn-3d} yields the stated limiting zero modes; for instance, in case (ii) with $d=3$,
\[
A_0=\frac{\mathcal{B}_2[r^{-1}]\bigl(\mathcal{B}_1[r^{-1}]-r_0^{-1}\mathcal{B}_1[1]\bigr)}{\Delta_0}
=\frac{(-R_2^{-2})\bigl(R_1^{-1}(\alpha_1+R_1^{-1})-\alpha_1 r_0^{-1}\bigr)}{-\alpha_1 R_2^{-2}}
=\frac1{R_1}-\frac1{r_0}+\frac1{\alpha_1 R_1^{2}},
\]
and the other three computations are identical in structure. Nonvanishing of the $n\ge1$ determinants in either single-Neumann limit follows from Section~\ref{sec:limits}. At $\alpha_1=\alpha_2=0$, direct evaluation gives $\Delta_n=\frac{n^2}{R_1R_2}\bigl((R_1/R_2)^n-(R_2/R_1)^n\bigr)<0$ in dimension two and $\Delta_n=n(n+1)\bigl(R_1^{n-1}R_2^{-n-2}-R_2^{n-1}R_1^{-n-2}\bigr)<0$ in dimension three. Termwise passage to the limit is justified by the uniform geometric bounds of Lemmas~\ref{lem:conv-2d}--\ref{lem:conv-3d} together with the scaled modal systems of Section~\ref{sec:limits}.
\end{proof}

\begin{remark}
No regularization is needed here, in sharp contrast with the ball: a \emph{single} Neumann condition on a shell does not break well-posedness, because the other boundary component still carries positive impedance and the zero mode remains uniquely determined. This is visible analytically in the fact that $\Delta_0$ stays bounded away from zero when only one $\alpha_i$ vanishes. Two structural asymmetries between cases (i) and (ii) are worth noting. First, the inner-Neumann limit kills the logarithmic/radial zero mode ($B_0=0$), whereas the outer-Neumann limit produces a universal value $B_0=1/(2\pi)$ in dimension two and $B_0=-1$ in dimension three, independent of $\alpha_1$. Second, the flux is carried entirely by the Robin boundary: at $\alpha_2=0$ one has $\int_{|x|=R_2}\partial_n G\,\mathrm{d}s=-\alpha_2\int_{|x|=R_2}G\,\mathrm{d}s=0$ identically, so the outer-Neumann kernel channels the whole unit flux through the inner boundary, and symmetrically in case (i).
\end{remark}

\subsection{Double Neumann limit and regularization}\label{subsec:double-neu}

When \emph{both} impedances vanish, the situation changes: $\Delta_0\to0$ and the zero mode becomes singular. The explicit formulas allow us to track this singularity precisely.

\begin{theorem}[Double Neumann regularization]\label{thm:double-neu}
Let $(\alpha_1,\alpha_2)\to(0,0)$ along a path for which $\alpha_2/\alpha_1\to\kappa\in[0,\infty]$, and define
\begin{equation}\label{eq:C-alpha}
C(\alpha)=
\begin{cases}
\dfrac{1}{2\pi\bigl(\alpha_1R_1+\alpha_2R_2\bigr)},& d=2,\\[10pt]
\dfrac{1}{\alpha_1R_1^{2}+\alpha_2R_2^{2}},& d=3.
\end{cases}
\end{equation}
Then $A_0-C(\alpha)$ converges to the explicit constant
\begin{equation}\label{eq:lim-const}
L_d(\kappa)=
\begin{cases}
\dfrac{1}{2\pi}\left[\dfrac{R_1\ln(r_0/R_1)+\kappa R_2\ln R_2}{R_1+\kappa R_2}-\dfrac{\kappa R_1R_2\ln(R_2/R_1)}{(R_1+\kappa R_2)^2}\right],& d=2,\\[14pt]
\dfrac{R_1^{3}r_0-R_1^{4}-\kappa R_1^{2}R_2^{2}-\kappa^{2}R_2^{3}r_0}{r_0\,(R_1^{2}+\kappa R_2^{2})^{2}},& d=3,
\end{cases}
\end{equation}
all coefficients $A_n,B_n$ $(n\ge1)$ converge to finite limits, and
\[
B_0\ \longrightarrow\ B_0^{*}=
\begin{cases}
\dfrac{1}{2\pi}\cdot\dfrac{R_1}{R_1+\kappa R_2},& d=2,\\[10pt]
-\dfrac{R_1^{2}}{R_1^{2}+\kappa R_2^{2}},& d=3,
\end{cases}
\]
with the expressions interpreted by continuity when $\kappa=\infty$. Set $S(\alpha)=\alpha_1|\Gamma_1|+\alpha_2|\Gamma_2|$, where $\Gamma_i=\{x:|x|=R_i\}$, and define the regularized family $\widetilde G_\alpha=G_\alpha-1/S(\alpha)$. Then $\widetilde G_\alpha$ converges uniformly on compact subsets of $\overline{\Omega}\setminus\{x_0\}$ to a function $G_N$ satisfying
\[
\Delta G_N=-\delta(x-x_0),
\]
with the constant-flux boundary conditions
\begin{equation}\label{eq:flux-2d}
\ \partial_n G_N=-\frac{B_0^{*}}{R_1}\ \ (|x|=R_1),\qquad
\partial_n G_N=-\frac{1}{2\pi R_2}+\frac{B_0^{*}}{R_2}\ \ (|x|=R_2),\qquad d=2,\qquad
\end{equation}
\begin{equation}\label{eq:flux-3d}
\partial_n G_N=\frac{B_0^{*}}{4\pi R_1^{2}}\ \ (|x|=R_1),\qquad 
\partial_n G_N=-\frac{1}{4\pi R_2^{2}}-\frac{B_0^{*}}{4\pi R_2^{2}}\ \ (|x|=R_2),\qquad d=3.
\end{equation}
Explicitly, $G_N=\phi_d+v_N$, where $v_N$ is given by \eqref{eq:v-general-2d} (resp.\ \eqref{eq:v-general-3d}) with $\alpha_1=\alpha_2=0$ in all coefficients of order $n\ge1$ and with the zero-mode contribution $L_2(\kappa)+B_0^{*}\ln r$ in dimension two and $(L_3(\kappa)+B_0^{*}/r)/(4\pi)$ in dimension three (up to the irrelevant additive constant $L_d(\kappa)$).
\end{theorem}

\begin{proof}
The two-dimensional expansions
\[
\Delta_0=\frac{\alpha_1}{R_2}+\frac{\alpha_2}{R_1}+O(\alpha_1\alpha_2),\qquad
A_0=\frac{1}{2\pi(\alpha_1R_1+\alpha_2R_2)}+O(1),\qquad
B_0=\frac{1}{2\pi}\cdot\frac{R_1}{R_1+\kappa R_2}+o(1)
\]
follow by inserting \eqref{eq:B-values} into \eqref{eq:A0-B0} and keeping the leading terms; the three-dimensional expansions
\[
\Delta_0=-\Bigl(\frac{\alpha_1}{R_2^{2}}+\frac{\alpha_2}{R_1^{2}}\Bigr)+O(\alpha_1\alpha_2),\qquad
A_0=\frac{1}{\alpha_1R_1^{2}+\alpha_2R_2^{2}}+O(1),\qquad
B_0=-\frac{R_1^{2}}{R_1^{2}+\kappa R_2^{2}}+o(1)
\]
follow likewise from \eqref{eq:B-values-3d} and \eqref{eq:An-Bn-3d}; along a fixed-$\kappa$ path, expanding the zero-mode formulas of \eqref{eq:A0-B0} and \eqref{eq:An-Bn-3d} to the next order gives the explicit limit $L_d(\kappa)$ of \eqref{eq:lim-const}. The subtraction of $1/S(\alpha)$ is identified by integrating the Robin conditions over $\partial\Omega$: since $\Delta G_\alpha=-\delta_{x_0}$, one has $\sum_{i=1}^2\alpha_i\int_{\Gamma_i}G_\alpha\,\mathrm{d}s=\sum_{i=1}^2\alpha_i|\Gamma_i|\langle G_\alpha\rangle_{\Gamma_i}=1$ so the divergent boundary level of $G_\alpha$ is exactly $1/S(\alpha)$; in dimension two $1/S(\alpha)=C(\alpha)$, while in dimension three $1/S(\alpha)=C(\alpha)/(4\pi)$, the factor $|Y_{00}|^2=1/(4\pi)$ reflecting that $C(\alpha)$ is the divergent \emph{coefficient} of the zero mode rather than its value in the kernel. Here we use $\mathcal{B}_i[r^{-1}]\to\pm R_i^{-2}$ as $\alpha_i\to0$ with the sign determined by the inward/outward normal. For $n\ge1$ the determinants are nondegenerate at $\alpha_1=\alpha_2=0$, as noted in the proof of Theorem~\ref{thm:neu-lim}, so the corresponding coefficients converge; the scaled-system bounds of Section~\ref{sec:limits} are uniform in $\alpha$ and justify the termwise limit. The limiting function is therefore $\phi_d+v_N$ with $v_N$ as stated. To read off the boundary flux, write the regularized Robin conditions as $\partial_n\widetilde G_\alpha=-\alpha_i\widetilde G_\alpha-\alpha_i/S(\alpha)$ on $\Gamma_i$: the first term tends to zero uniformly ($\widetilde G_\alpha$ is bounded by the uniform modal bounds above), while $\alpha_1/S(\alpha)\to(|\Gamma_1|+\kappa|\Gamma_2|)^{-1}$ and $\alpha_2/S(\alpha)\to\kappa(|\Gamma_1|+\kappa|\Gamma_2|)^{-1}$, giving the constant flux densities \eqref{eq:flux-2d}--\eqref{eq:flux-3d} directly. Equivalently: the flux of $v_N$ across $\Gamma_1$ comes from its zero mode ($B_0^{*}\ln r$ in dimension two, $(B_0^{*}/(4\pi))r^{-1}$ in dimension three), the inner flux of $\phi_d$ being zero since the source lies outside the inner ball, and on $\Gamma_2$ one must add the flux of $\phi_d$ across the outer boundary, which has density $-1/(2\pi R_2)$ in dimension two and $-1/(4\pi R_2^{2})$ in dimension three.
\end{proof}

\begin{remark}[Path dependence of the flux distribution]\label{rem:path}
The limiting flux is constant on each boundary component, but its distribution between the two components depends on $\kappa$. In dimension two the total fluxes are $-2\pi B_0^{*}$ across $|x|=R_1$ and $-1+2\pi B_0^{*}$ across $|x|=R_2$, summing to $-1$. Along the symmetric path $\kappa=1$,
\[
B_0^{*}=\frac{R_1}{2\pi(R_1+R_2)},
\]
and both flux densities equal $-1/[2\pi(R_1+R_2)]=-1/|\partial\Omega|$. In dimension three the total fluxes are $B_0^{*}$ across $|x|=R_1$ and $-1-B_0^{*}$ across $|x|=R_2$. The uniform-flux gauge $\partial_nG_N=-1/|\partial\Omega|$ on both spheres holds precisely when
\[
\kappa=1,\qquad
B_0^{*}=-\frac{R_1^{2}}{R_1^{2}+R_2^{2}}.
\]
Thus the symmetric path is the uniform-flux path in \emph{both} dimensions. Along this path, after scaling to Rago's normalization $R_2=1$, $R_1=a$, the limiting kernel coincides with the explicit uniform-flux Neumann shell kernel of Rago~\cite{Rago2025} up to an additive constant (accounting for the zero-average normalization used there): the nonzero modes agree mode by mode, and at the function level the radial coefficient of the zero mode satisfies
\[
-\frac{B_0^{*}}{4\pi}=\frac{a^{2}}{4\pi(1+a^{2})}=C_0,
\]
which is Rago's constant $C_0=\frac{a^{N-1}}{(N-2)\omega_{N-1}(1+a^{N-1})}$ for $N=3$; the identity is exact, and it has been verified symbolically and numerically to machine precision, as has the term-by-term agreement of the nonconstant modes (the same comparison applies in dimensions $N\ge4$ through Remark~\ref{rem:higher-d}). Rago's kernel thus emerges as the distinguished symmetric member of the limiting family, the two constructions providing independent derivations of the same uniform-flux kernel. Along a general path, flux concentrates preferentially on the boundary whose impedance vanishes more slowly. At a formal structural level, this family of limits is the multiply connected analogue of the interpolation principle underlying the modified harmonic Robin function of Begehr and Vaitekhovich~\cite{BegehrVaitekhovich2013} and of its doubly connected ring-domain version~\cite{Begehr2026}, with $\kappa$ playing the role of an interpolation parameter.
\end{remark}

\begin{remark}
The coefficient-level subtraction is $C(\alpha)$; the kernel-level subtraction is $1/S(\alpha)$, namely $C(\alpha)$ in two dimensions and $C(\alpha)/(4\pi)$ in three. All nonconstant modes of the correction remain uniformly bounded and converge. Moreover, along the symmetric path $1/S(\alpha)=1/(\alpha|\partial\Omega|)$ in both dimensions, in agreement with the corresponding regularization on a disk or ball.
\end{remark}

\begin{remark}[Consistency with the disk and ball kernels]\label{rem:consistency}
The shell formulas pass an independent consistency test: letting the inner boundary collapse, they reproduce the classical simply connected kernels exactly. Concretely, take the inner-Dirichlet limit $\alpha_1\to\infty$ of Theorem~\ref{thm:dir-lim} and then let $R_1\to0^{+}$. In dimension two the mixed-system solution \eqref{eq:dir-coeff} forces $B_n\to0$ (the term $R_1^{2n}/(2\pi n r_0^{\,n})$ vanishes with $R_1$), and the outer Robin row gives
\[
A_n\ \longrightarrow\ \frac{(n-\alpha_2R_2)\,r_0^{n}}{2\pi n\,(n+\alpha_2R_2)\,R_2^{2n}}\qquad(n\ge1),
\]
which is exactly the Fourier series of the Robin kernel of the disk obtained by Sadybekov et al.~\cite{Sadybekov} and Begehr and Vaitekhovich~\cite{BegehrVaitekhovich2013}; the zero mode requires more care, since $B_0\ln R_1$ is of order one despite $B_0\to0$, and solving the $2\times2$ zero-mode system asymptotically gives $A_0\to\frac{1}{2\pi}\bigl(\ln R_2+1/(\alpha_2R_2)\bigr)$, again the exact disk value. In dimension three the same procedure yields
\[
\frac{2n+1}{4\pi}A_n\ \longrightarrow\ \frac{1}{4\pi}\,\frac{n+1-\alpha_2R_2}{n+\alpha_2R_2}\,\frac{r_0^{n}}{R_2^{2n+1}}\qquad(n\ge0),
\]
the Gegenbauer series of the Robin kernel of the ball~\cite{Karachik} (see also~\cite{YangBall}), with the zero-mode limit $A_0\to\frac{1}{\alpha_2R_2^{2}}-\frac{1}{R_2}$ generated by the vanishing term $B_0/R_1$, $B_0=O(R_1)$. This collapse consistency is a nontrivial check on the sign and normalization conventions of the shell construction.
\end{remark}

\begin{remark}[Relation to the Helmholtz equation]\label{rem:helmholtz}
The kernels constructed here are the exact $k\to0^{+}$ limits of the explicit Robin Green's functions for the Helmholtz equation on annuli and spherical shells obtained in the companion work~\cite{YangHelmholtz}; the present derivation is self-contained and algebraic at the coefficient level, and does not require passing to the limit in Bessel-function quotients. The limit is taken at the level of the kernel: the individual modal coefficients degenerate as $k\to0^{+}$ (in two dimensions the divergent constant $-(2\pi)^{-1}\ln(k/2)$ of $\frac{i}{4}H_{0}^{(1)}(k|x-x_{0}|)$ is absorbed by the zero mode of the correction), while the sums converge uniformly on compact subsets of $\overline{\Omega}\setminus\{x_{0}\}$.
The zero-mode degeneracy analysed in Theorem~\ref{thm:double-neu} has no fixed-$k$ counterpart: for fixed $k>0$ the Neumann--Helmholtz problem on the shell is uniquely solvable unless $k^{2}$ belongs to the discrete set of Neumann eigenvalues, so the zero-mode system remains nonsingular as $(\alpha_{1},\alpha_{2})\to(0,0)$. Equivalently, the zero eigenvalue of the Neumann Laplacian at $k=0$ bifurcates, for $k>0$, into the discrete positive Neumann resonances of~\cite{YangHelmholtz}, at which the kernel has poles. The limits $(\alpha_{1},\alpha_{2})\to(0,0)$ and $k\to0^{+}$ therefore do not commute.
\end{remark}

\section{Numerical Verification}\label{sec:numerical}

We verify the explicit formulas in two complementary ways: the harmonic correction $v(x)$ is checked against boundary data $g_i=-\mathcal{B}_i[\phi]$ evaluated directly from the closed form of the fundamental solution, independently of the modal series, so that the comparison measures the correctness of the coefficients rather than the convergence of the series; and the limiting kernels of Section~\ref{sec:limits} are checked at the function level, where their defining boundary conditions can be tested against the explicit limit values. Throughout, $R_1=1$, $R_2=2$, $\alpha_1=1$, $\alpha_2=0.5$, $r_0=1.5$.

\subsection{The master Robin kernels}\label{subsec:master-verify}

\begin{figure}[htbp]
\centering
\includegraphics[width=0.66\textwidth]{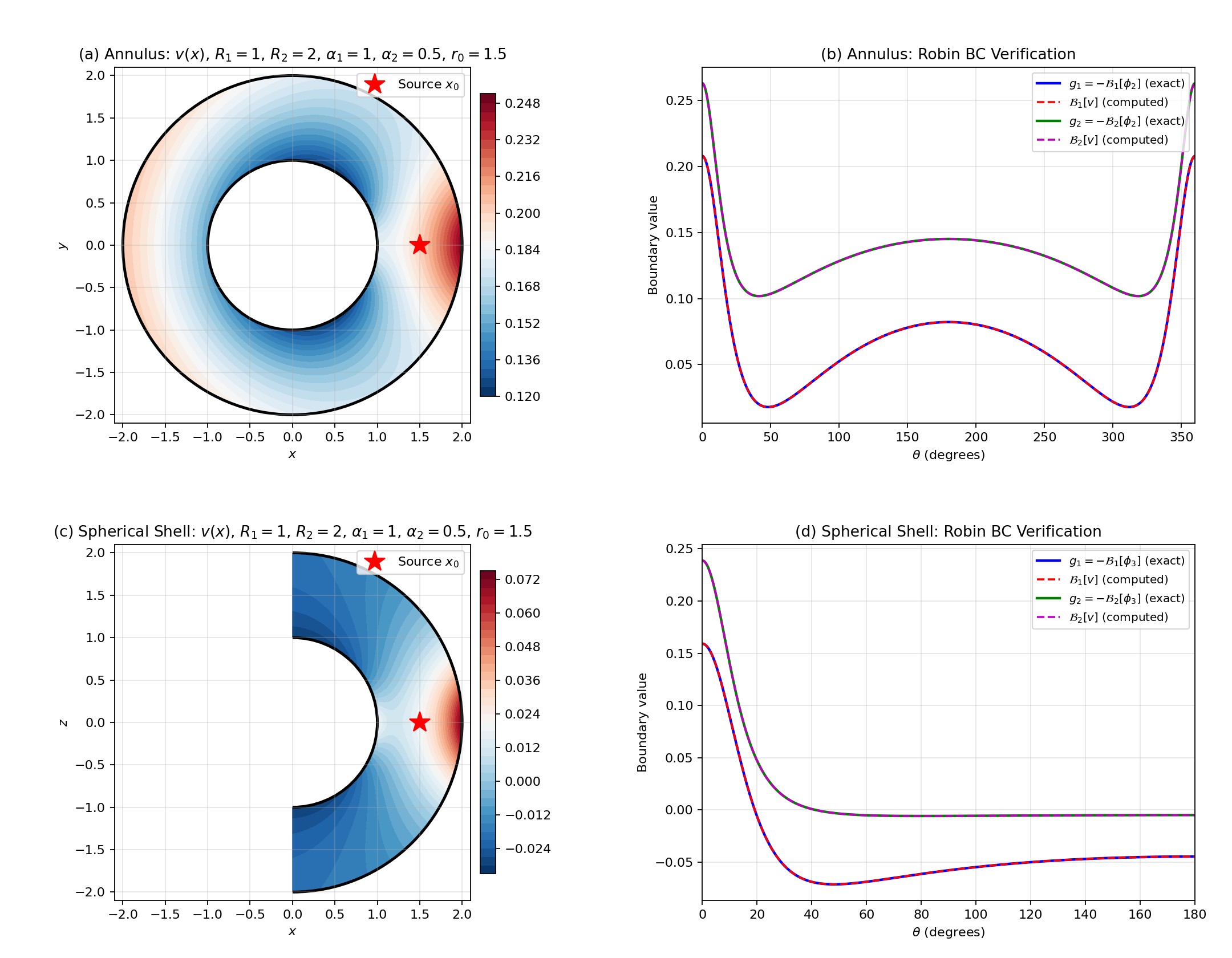}
\caption{Numerical verification of the Robin boundary conditions for the harmonic correction $v(x)$ on (a,b) the annulus and (c,d) the spherical shell. Parameters: $R_1=1$, $R_2=2$, $\alpha_1=1$, $\alpha_2=0.5$, $r_0=1.5$, $\theta_0=0$. (a,c) Contour plots of $v(x)$ in the cross-sectional plane. (b,d) Comparison of the exact boundary data $g_i = -\mathcal{B}_i[\phi]$ (solid lines) with the computed boundary values $\mathcal{B}_i[v]$ (dashed lines), showing excellent agreement. The truncation order is $N=100$ for the annulus and $N=60$ for the spherical shell.}
\label{fig:verification}
\end{figure}

For the annulus (Theorem~\ref{thm:annulus}, $N=100$) and the spherical shell (Theorem~\ref{thm:shell}, $N=60$; the on-axis source reduces the double sum to Legendre modes via the addition formula \eqref{eq:addition}) we compare the boundary values $\mathcal{B}_i[v]$ with $g_i$ on each boundary component. Figure~\ref{fig:verification} shows the correction and the boundary traces; the maximum errors are reported in Table~\ref{tab:verification}. For the annulus both errors are at the level of machine precision, as expected from the exactness of the closed-form coefficients; the larger outer error of the shell reflects the slower geometric decay of the outer modal tail, governed by $q=r_0/R_2$ (Lemma~\ref{lem:conv-3d}). We also tested a genuinely non-axisymmetric source ($\theta_0=\pi/3$, $\varphi_0=\pi/5$) with the full double sum over $n$ and $m$: the sampled maxima agree with the values of Table~\ref{tab:verification}, as rotational invariance predicts, and the test independently exercises the complex-conjugation convention and the summation over all angular orders.

\begin{table}[htbp]
\centering
\caption{Numerical verification of Robin boundary conditions for the harmonic correction $v(x)$.}
\label{tab:verification}\vspace{0.2cm}
\begin{tabular}{@{}lccc@{}}
\toprule
\textbf{Domain} & \textbf{Truncation $N$} & \textbf{Inner boundary error} & \textbf{Outer boundary error} \\
\midrule
Annulus (2D) & 100 & $4.72\times 10^{-16}$ & $7.58\times 10^{-14}$ \\
Spherical shell (3D) & 60 & $1.79\times 10^{-10}$ & $1.22\times 10^{-7}$ \\
\bottomrule
\end{tabular}
\end{table}

\subsection{Verification of the limiting kernels}\label{subsec:limits-verify}

For the Dirichlet limit (Theorem~\ref{thm:dir-lim}) we evaluate the full kernel at $\alpha_1=10^{2},10^{4},10^{6}$ with $\alpha_2=0.5$ and record $\max_{|x|=R_1}|G|$: the values $7.637\times10^{-3}$, $7.830\times10^{-5}$, $7.832\times10^{-7}$ in two dimensions and $8.058\times10^{-3}$, $8.467\times10^{-5}$, $8.471\times10^{-7}$ in three decay like $\alpha_1^{-1}$, confirming $G_{\mathrm{D}1}=0$ on $|x|=R_1$.

For the double Neumann limit (Theorem~\ref{thm:double-neu}) we compute $\widetilde G_\alpha=G_\alpha-1/S(\alpha)$ at $\alpha_1=\varepsilon$, $\alpha_2=\kappa\varepsilon$ with $\varepsilon=10^{-4}$, and sample $\partial_n\widetilde G_\alpha$ on both boundary components. Along the symmetric path $\kappa=1$ the flux densities agree with the uniform value $-1/|\partial\Omega|$ to within $6.9\times10^{-5}$ in two dimensions and $3.3\times10^{-5}$ in three; along the asymmetric path $\kappa=2$ they agree with $-(|\Gamma_1|+\kappa|\Gamma_2|)^{-1}$ on $|x|=R_1$ and $-\kappa(|\Gamma_1|+\kappa|\Gamma_2|)^{-1}$ on $|x|=R_2$ to within $1.4\times10^{-4}$ and $6.6\times10^{-5}$, respectively. These deviations decay linearly in $\varepsilon$, as the regularized boundary condition $\partial_n\widetilde G_\alpha=-\alpha_i\widetilde G_\alpha-\alpha_i/S(\alpha)$ predicts. Unlike the coefficient-level checks above, these tests verify the flux identities \eqref{eq:flux-2d}--\eqref{eq:flux-3d} at the level of the kernel itself, where the $|Y_{00}|^2=1/(4\pi)$ normalization of the zero mode is visible.

All computations are performed in double precision, so the reported residuals include both truncation and floating-point contributions.

\section{Conclusion and Outlook}\label{sec:conclusion}

We have constructed explicit Robin Green's functions for the Laplace equation on annuli and spherical shells with independent impedances on the two boundary components. The harmonic correction has closed algebraic modal coefficients, and its series and radial derivative converge uniformly up to the boundary. The two Robin conditions couple the regular and singular radial modes through nonsingular $2\times2$ systems; this coupling, rather than any conflict between the boundary conditions, is the essential distinction from the disk and ball constructions.

The limiting analysis identifies the classical Dirichlet, Neumann, and mixed problems within the same Robin family. In particular, the two single-Neumann limits have different zero-mode structures, while the double Neumann limit becomes explicit after the subtraction of a single explicit divergent constant. The resulting constant-flux kernel depends on the limiting impedance ratio: the symmetric path gives uniform flux in both dimensions, recovering the uniform-flux shell kernel of~\cite{Rago2025}. This path-dependent resolution of the Neumann degeneracy is the main structural consequence of the explicit two-parameter family. In this sense the explicit two-parameter Robin family unifies, within a single formula, the nine Dirichlet/Robin/Neumann boundary-condition combinations on the two boundary components (Table~\ref{tab:nine}), the pure Neumann combination being the only one that requires regularization.

Numerical tests verify the master kernels against independently evaluated boundary data and confirm the constant-flux conditions of the limiting kernels, including the path-dependent flux distribution. The corresponding Helmholtz kernels, resonance spectra, and impedance-recovery questions are treated in the companion work~\cite{YangHelmholtz}. Multilayer extensions will be investigated elsewhere.

\end{document}